\documentclass[preprint,12pt]{elsarticle}
\usepackage{amsthm,amsmath,amssymb}
\usepackage{mathrsfs}
\usepackage{bm}
\usepackage{multirow}
\usepackage{booktabs}
\usepackage{algorithm}
\usepackage{algorithmic}
\usepackage{subfigure}
\usepackage{float}
\usepackage{placeins}
\usepackage{tikz}
\usepackage{hyperref}
\hypersetup{
  hidelinks,
  pdftitle={Quantitative rapid observer-based feedback stabilization of the Kuramoto-Sivashinsky equation over general domain},
  pdfauthor={Lu Chen, Zhong-Jie Han, Kai Liu},
  pdfkeywords={Quantitative rapid stabilization, Kuramoto-Sivashinsky equation, Lebeau-Robbiano spectral inequality, output-feedback control}
}
\journal{Systems \& Control Letters}
\biboptions{sort&compress}

\makeatletter

\newcommand{\Rmnum}[1]{\expandafter\@slowromancap\romannumeral #1@}
\makeatother

\newcommand{\Dc}{\big(\Delta+\tfrac{c}{2}I\big)}
\newtheorem{theorem}{Theorem}[section]                   
\newtheorem{proposition}{Proposition}[section]

\newtheorem{remark}{Remark}[section]

\numberwithin{equation}{section}
\def\diag{{\rm diag}}

\begin{document}
\begin{frontmatter}

\title{Quantitative rapid observer-based feedback stabilization of the Kuramoto-Sivashinsky equation over general domain\tnoteref{funding}}
\tnotetext[funding]{This work was supported by National Natural Science Foundation of China NSFC-62473281, 12571484.}

\author[tju]{Lu Chen}
\author[tju]{Zhong-Jie Han}
\author[tju]{Kai Liu\corref{corresponding}}
\ead{k\_liu@tju.edu.cn}
\cortext[corresponding]{Corresponding author.}

\affiliation[tju]{organization={School of Mathematics and KL-AAGDM, Tianjin University},
  city={Tianjin},
  postcode={300350},
  country={P. R. China}}

\begin{abstract}
 In this work, we investigate the quantitative rapid output-feedback stabilization for the multi-dimensional nonlinear Kuramoto–Sivashinsky equation with clamped boundary conditions. We first construct a finite-dimensional state-feedback control to achieve quantitative local exponential stabilization at any prescribed decay rate. In particular, motivated by Xiang [S.~Xiang, ESAIM Control Optim. Calc. Var. 30 (2024) 40],
 we employ a Lebeau–Robbiano-type spectral inequality to derive an explicit decay estimate depending only on the geometry, the system parameter and the prescribed decay rate. We then develop a novel Luenberger-type observer to track the system state online. By combining the state-feedback design with the proposed observer, we obtain an observer-based output-feedback law that ensures rapid and quantitative stabilization of the system. Numerical simulations illustrate the effectiveness of the proposed control design method.
\end{abstract}


\end{frontmatter}

\section{Introduction}
  \subsection{Background}
 The Kuramoto–Sivashinsky equation (KSE) was first introduced by Kuramoto et al \cite{kuramoto1975formation,kuramoto1978diffusion,kuramoto1976persistent} and by Sivashinsky \cite{ashinsky1988nonlinear}. It is an important class of partial differential equations (PDEs) to model various complex spatiotemporal phenomena, including chemical reaction–diffusion processes, flame front propagation,  viscous fluid flows and so on \cite{kuramoto1975formation,ashinsky1988nonlinear,christofides2012nonlinear}. 
However, the dynamics governed by the KSE may be unstable \cite{liu2001stability}, and practical applications therefore call for appropriate control strategies to stabilize the unstable system.  For instance, in two-phase annular flow in a vertical tube, the KSE can be used to model the evolution of the falling liquid-film thickness; yet wave interactions and irregularities may trigger unstable spatiotemporal behavior, which motivates the study of feedback control for the flow dynamics reported in \cite{yang2013boundary}. 

Actually, over the past decades, a broad range of control design methodologies has been developed for the KSE, including but not limited to  backstepping boundary control \cite{coron2015fredholm,krstic2008boundary}, finite-dimensional control  \cite{katz2021finite,lhachemi2023local,katz2021regional,lhachemi2025boundary}, and model predictive control (MPC) \cite{yang2013boundary,dubljevic2010boundary}. To illustrate these developments, we mention a few representative results. For instance, Liu and Krsti\'{c} \cite{liu2001stability} established $H^2$-stabilization via boundary state feedback, while Coron and L\"{u} \cite{coron2015fredholm} achieved local rapid exponential stabilization by constructing a feedback law through a Fredholm-type transform. In addition, to address the KSE in the presence of input/state constraints, Yang and Dubljevi\'{c} \cite{yang2013boundary} adopted an MPC strategy and achieved asymptotic stabilization of the KSE. For the sampled-data case, Kang and Fridman studied a distributed sampled-data controller for the KSE in \cite{kang2018distributed}, establishing regional exponential stability via a time-delay approach and Lyapunov–Krasovskii method. 

These approaches have their own merits. Among them, finite-dimensional control designs are particularly attractive in practice, as it  makes numerical computation and practical implementation considerably more tractable than  infinite-dimensional control strategies \cite{lhachemi2025boundary}.  Regarding to the finite-dimensional control, Katz and Fridman \cite{katz2021finite} studied finite-dimensional boundary output-feedback stabilization for linear KSE under point measurements. Meanwhile, they developed an observer-based controller for systems derived linear matrix inequality (LMI) conditions guaranteeing that the system is exponentially stable. More recently, Lhachemi \cite{lhachemi2023local} established finite-dimensional output-feedback control and achieve the local exponential stabilization for a nonlinear KSE. However, to the best of the authors' knowledge, the finite-dimensional control design for the KSE over general multi-dimensional domain remains largely open.

The objective of this paper is to develop a finite-dimensional control design that stabilizes the multidimensional KSE.  
Specifically, for each prescribed decay rate $\sigma>0$, we want to design the feedback law under which the closed-loop energy $E(t)$ satisfies
\begin{equation*}
    E(t)\leq C_{\sigma}e^{-\sigma t}E(0),
\end{equation*}
where  $C_{\sigma}$ is a  explicit constant depending on $\sigma$, the spatial domain and the control region. Hereafter, we refer to $C_{\sigma}$ as the quantitative decay coefficient and $\sigma$ as the decay rate. In this direction,  Xiang \cite{xiang2024quantitative} developed an elegant  Lyapunov method for the multidimensional heat equation. The method combines the Lebeau--Robbiano spectral inequality with finite-dimensional feedback to achieve quantitative rapid and finite-time stabilization.

This quantitative guarantee is vital for feedback control, enabling explicit estimation of the control energy required to stabilize the system from any given initial condition.
Moreover, this can be regarded as a foundational step toward finite-time stabilization. 
These practical advantages motivate the study of quantitative rapid stabilization for the multi-dimensional KSE. 

A major practical challenge for the KSE is that only partial state measurements are typically available, which makes it necessary to design an observer to reconstruct the full state, the relevant works can be seen in \cite{katz2021regional,kang2018distributed,kang2021sampled,katz2020finite,karafyllis2024sampled}. For instance, Karafyllis and Ahmed-Ali \cite{karafyllis2024sampled} developed a sampled-data observer for linear Kuramoto--Sivashinsky systems with non-local outputs via an inter-sample output predictor, and established exponential stability of the corresponding estimation error dynamics. 
Ahmed-Ali et al.~\cite{ahmedali2025adaptive} used modal decomposition to design a finite-dimensional adaptive observer for a class of linear KSEs with delayed local measurements.
However, the overall closed-loop system is composed of the plant, the controller and the observer. Achieving quantitative rapid stabilization for this system imposes additional requirements on the observer design.

\begin{figure}
     \centering
     \begin{tikzpicture}[scale=1]
     \fill[gray!8] plot[smooth cycle,tension=0.8] coordinates {(-3.1,0.2) (-2.4,1.5) (-0.9,1.9) (0.6,1.55) (2.0,1.95) (3.2,0.9) (3.0,-0.8) (1.6,-1.7) (-0.4,-1.45) (-2.2,-1.75)};
     \draw[thick] plot[smooth cycle,tension=0.8] coordinates {(-3.1,0.2) (-2.4,1.5) (-0.9,1.9) (0.6,1.55) (2.0,1.95) (3.2,0.9) (3.0,-0.8) (1.6,-1.7) (-0.4,-1.45) (-2.2,-1.75)};
     \fill[blue!25] plot[smooth cycle,tension=0.9] coordinates {(-2.3,0.1) (-1.7,0.95) (-0.9,0.7) (-0.8,-0.3) (-1.5,-0.95) (-2.2,-0.6)};
     \draw[blue!70!black,thick] plot[smooth cycle,tension=0.9] coordinates {(-2.3,0.1) (-1.7,0.95) (-0.9,0.7) (-0.8,-0.3) (-1.5,-0.95) (-2.2,-0.6)};
     \fill[red!20] plot[smooth cycle,tension=0.9] coordinates {(0.9,0.3) (1.5,1.15) (2.4,0.95) (2.6,0.0) (2.0,-0.9) (1.2,-0.6)};
     \draw[red!70!black,thick] plot[smooth cycle,tension=0.9] coordinates {(0.9,0.3) (1.5,1.15) (2.4,0.95) (2.6,0.0) (2.0,-0.9) (1.2,-0.6)};
     \node at (-1.55,0.0) {$\omega_1$};
     \node at (1.8,0.1) {$\omega_2$};
     \node at (0.05,1.15) {$\Omega$};
     \node at (2.75,-1.55) {$\partial\Omega$};
     \node[blue!70!black,font=\small] at (-1.55,-1.25) {actuators};
     \node[red!70!black,font=\small] at (1.85,-1.25) {sensors};
     \end{tikzpicture}
     \caption{The domain $\Omega$ with control region $\omega_1$ and measurement region $\omega_2$}
     \label{fig:domain}
 \end{figure}
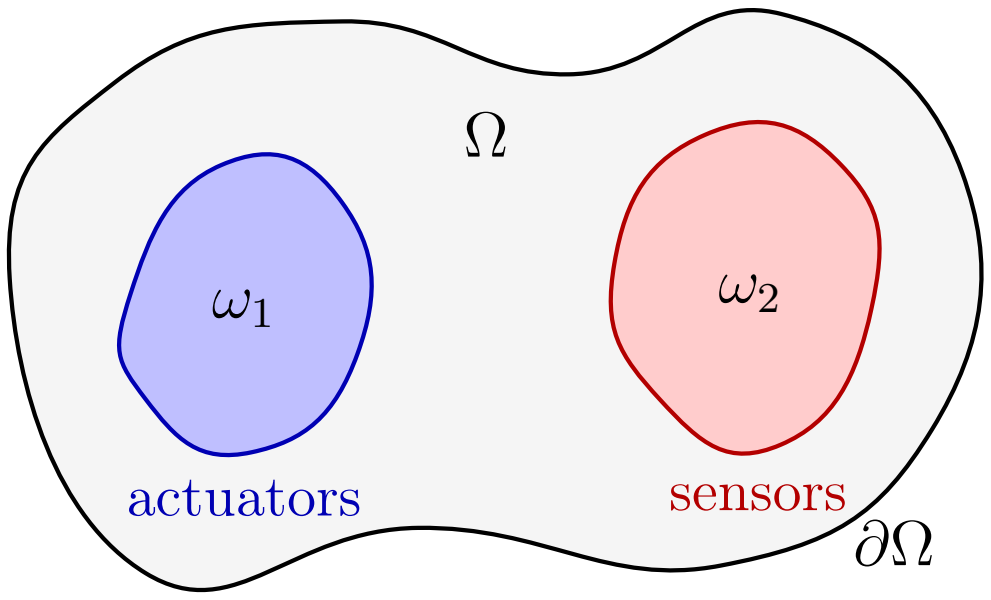

 In this work, we study the nonlinear Kuramoto–Sivashinsky equation on a multidimensional domain $\Omega$ with the clamped boundary condition. The control input is applied in a subdomain $\omega_1 \subset \Omega$, while the sensor is located in another subdomain $\omega_2 \subset \Omega$.  Figure \ref{fig:domain} shows one possible layout. Based on the measurements, we design a state observer to reconstruct the system state online. The main objective is to develop an observer-based feedback control strategy that achieves rapid exponential stabilization of the system with fully quantitative decay estimates.

\subsection{Problem formulation}\label{sec:intro-model}
Consider the Kuramoto-Sivashinsky equation:
\begin{equation}\label{sys}
\begin{cases}
\dot z(t,x)=-\Delta^2 z-c\Delta z-\tfrac12|\nabla z|^2
  +\chi_{\omega_1}U(t,x), & x\in\Omega,\\
z(t,x)=\partial_\nu z(t,x)=0, & x\in\partial\Omega,\\
z(0,x)=z^0(x), & x\in\Omega,
\end{cases}
\end{equation}
where $\Omega \subset \mathbb{R}^d$ is a bounded {connected} open set with $d\in\{1,2,3\}$ and smooth boundary $\partial\Omega$.
The function $z(t,x)$ denotes the state of the system, $\dot z(t,x)$ denotes the time derivative of the system state and $c>0$ is a constant parameter. 
Here, $\Delta$ and $\nabla$ denote the Laplacian and gradient with respect to the spatial variable $x=(x_1,\ldots,x_d)\in\Omega$, respectively, i.e., $\Delta z(t,x)=\sum_{i=1}^{d}\partial_{x_i}^{2}z(t,x)$ and $|\nabla z(t,x)|^{2}=\sum_{i=1}^{d}|\partial_{x_i}z(t,x)|^{2}$.
$\partial_\nu$ denotes the outward normal derivative. Moreover, $\chi_{\omega_1}$ denotes the characteristic function of $\omega_1$.
$U\left(t,x\right)$ refers to the control input to be designed. $z^0\left(x\right)\in H^2_0(\Omega)$ is the initial value. 
We introduce the eigenvalue problem
\begin{equation}\label{2}
\begin{cases}
\Dc^2\phi=\lambda\phi, & x\in\Omega,\\
\phi=\partial_\nu\phi=0, & x\in\partial\Omega.
\end{cases}
\end{equation}
By 
\cite[Section 2]{freitas2026extremal}, we get that
$\Dc^2$ is self-adjoint and has compact resolvent.
For $f\in H^4(\Omega)\cap H_0^2(\Omega)$, integration by parts gives
\begin{equation*}
\langle\Dc^2f,f\rangle_{L^2(\Omega)}
=\|\Dc f\|_{L^2(\Omega)}^2\geq0.
\end{equation*}
If $\langle\Dc^2f,f\rangle_{L^2(\Omega)}=0$, then $\Dc f=0$.
Thus, $f$ satisfies
\begin{equation*}
\begin{cases}
\Delta f+\tfrac{c}{2}f=0, & x\in\Omega,\\
f=\partial_\nu f=0, & x\in\partial\Omega.
\end{cases}
\end{equation*}
By uniqueness for this Cauchy problem, $f=0$.
Consequently, the eigenvalues of \eqref{2} satisfy
\(
0<\lambda_1\leq\lambda_2\leq\cdots\leq\lambda_n
\leq\cdots\to+\infty,
\)
where each eigenvalue is repeated according to its multiplicity,
and the corresponding eigenfunctions
$\{\phi_n\}_{n\geq1}$ form an orthonormal basis
of $L^2(\Omega)$, with $\langle\phi_i,\phi_j\rangle_{L^2(\Omega)}=\delta_{ij}$
for all $i,j\geq1$, where $\delta_{ij}$ is the Kronecker delta.
We introduce the following spectral inequality.
\begin{proposition}\label{pro2}
Let $\omega_0$ be a nonempty open subset of $\Omega$.
There exists a constant $\kappa=\kappa(\Omega,\omega_0,c)>0$
such that, for every $\lambda>0$,
\begin{equation*}
    \|u\|_{L^2(\Omega)} \leq \kappa e^{\kappa\lambda^{\frac14}}\|u\|_{L^2(\omega_0)}, \enspace u \in \operatorname{span} \{ \phi_j \mid j \in \mathbb{N}, \, \lambda_j \leq \lambda \}.
\end{equation*}
\end{proposition}
{Proposition \ref{pro2} follows from the proof of \cite[Theorem 1.3]{le2019spectral}.}
The following unique continuation property is a standard consequence of the spectral inequality in Proposition \ref{pro2}.
\begin{proposition}\label{pro1}
For every $N\in\mathbb{N}^+$ and every nonempty open subset $\omega_0\subset\Omega$,
the symmetric matrix $\left(\langle\phi_i,\phi_j\rangle_{L^2(\omega_0)}\right)_{i,j=1}^{N}$
is positive definite.
\end{proposition}
Consider the measurement of system \eqref{sys}
\begin{equation}\label{y}  y\left(t\right)=\left(\int_{\omega_2}z\phi_1\;dx,\;\int_{\omega_2}z\phi_2\;dx,\;\ldots\;,\;\int_{\omega_2}z\phi_{N_2}\;dx\right)^{\top},
\end{equation}
where $\omega_2 \subset\Omega$ is an open subset. Such measurements are also studied in \cite{article46,article58}.

 In this work, we aim to design an observer for the multi-dimensional Kuramoto-Sivashinsky equation \eqref{sys} by using the measurement given in (\ref{y}), and then based on which, we develop an output feedback control strategy to quantitatively and  rapidly stabilize this system.

 \subsection{Novelties}
The main novelties of this work are listed as follows: 
 \begin{itemize}
    \item[(1)]   
    We establish quantitative rapid stabilization for a nonlinear multi-dimensional KSE using a finite-dimensional controller composed by two components. {The first component achieves stabilization of the KSE through
    a suitable choice of the state-feedback gain.} The second component then exploits a Lebeau-Robbiano spectral inequality to enforce any prescribed rapid decay rate. 

    \item[(2)] 
     We design a nonlinear Luenberger-type observer for the nonlinear KSE based on regional measurements on a subdomain. The error dynamics are coupled with the state through the nonlinear term. We therefore analyze the observer within the closed-loop system. Using a Lyapunov function for the state and the estimation error, we establish the rapidly exponential stability of the error system with an explicit decay estimate.

    \item[(3)] 
    This paper develops an observer-based quantitative rapid stabilization framework for the multi-dimensional KSE under the clamped boundary conditions. A key novelty is the derivation of an explicit, decay rate-dependent truncation rule: for each prescribed decay rate, the required truncation order is determined constructively. Finally, the stability of the resulting closed-loop system is established via a semigroup approach, which relies crucially on the above quantitative estimates together with the truncation rule.
\end{itemize}
\subsection{Notation}
For symmetric matrices $P,Q\in\mathbb{R}^{n\times n}$,
$P\preceq(\succeq)Q$ means that $Q-P$ is positive (negative) semidefinite. The Euclidean norm on $\mathbb{R}^n$ is denoted by $|\cdot|$. For $x\in \mathbb{R}^{n}$, let $|x|^2=x^{\top}x$. For $1\leq k<\infty$, let $L^k(\Omega)$ denote the Banach space of Lebesgue measurable functions on $\Omega$ with norm $\|f\|_{L^k(\Omega)}=(\int_\Omega|f(x)|^k\,dx)^{1/k}<\infty$.
The inner product on $L^2(\Omega)$ is $\langle f,g\rangle=\int_\Omega f(x)g(x)\,dx$. For $k\in\mathbb{N}^+$, let $H^{k}(\Omega)$ denote the Sobolev space $H^{k}(\Omega):=\{\, z\in L^{2}(\Omega)\mid  \partial^{a}z\in L^{2}(\Omega)\ \text{ for all } |a|\le k \,\}$, endowed with the norm $\|z\|_{H^{k}(\Omega)}^{2}=\sum_{|a|\le k}\|\partial^{a}z\|_{L^{2}(\Omega)}^{2}$, let $H^k_0(\Omega)$ be the closure of $C_c^\infty(\Omega)$ in $H^k(\Omega)$, and let $H^{-k}(\Omega)$ be the dual space of $H^k_0(\Omega)$.
\subsection{Organization}
The remainder of the paper is organized as follows. Section \ref{sec:state-feedback} presents the state-feedback control design for system \eqref{sys} and its stability analysis. Section \ref{sec:output-feedback} develops the observer design and establishes quantitative rapid stabilization under output feedback. Section \ref{numerical} provides numerical experiments that validate the effectiveness of the method. Section \ref{conclusion} concludes the paper.

 \section{State-feedback control} \label{sec:state-feedback}
In this section, we consider the state-feedback control case under the assumption that the full state is available, and design a stabilizing control law. This result serves as a preparatory step for the observer-based output-feedback control design developed in Section \ref{sec:output-feedback}.

Using modal decomposition, we write the solution to \eqref{sys} as
\begin{equation*}
z\left(t,x\right)=\sum_{n=1}^{\infty}z_n\left(t\right)\phi_n\left(x\right),\enspace z_n\left(t\right)=\langle z\left(t,\cdot\right),\phi_n(\cdot) \rangle
\end{equation*}
with $\{\phi_n\}_{n\in \mathbb{N}^+}$ defined as in (\ref{2}). For $n\in\mathbb{N}^+$, differentiating both sides of $z_n\left(t\right)=\langle z\left(t,\cdot\right),\phi_n(\cdot) \rangle$ along \eqref{sys}, integrating by parts and using \eqref{2} yields
\begin{equation*}
\begin{cases}
    \dot{z}_n(t)=\bigl(-\lambda_n+\tfrac{c^2}{4}\bigr)z_n(t)
    -\tfrac{1}{2}\bigl\langle|\nabla z(t,\cdot)|^2,\phi_n\bigr\rangle
    +\langle\chi_{\omega_1} U(t,x),\phi_n\rangle,\\
    z_n(0)=\langle z^0(\cdot),\phi_n\rangle.
\end{cases}
\end{equation*}
Let $\sigma_1>0$ be a prescribed decay rate. Define
\begin{equation}\label{tilde_lambda}
    N_1=\max\Big\{n\in\mathbb N^+:\lambda_n\le \frac{13c^2}{18}+3\sigma_1\Big\}.
\end{equation}
Similar to \cite{xiang2024quantitative,lu2014robust}, we design the control input as follows
\begin{equation}\label{U}   U\left(t,x\right)=\sum_{i=1}^{N_1}u_i\left(t\right)\phi_i\left(x\right),
\end{equation}
where $u_i,\;i=1,2,...,N_1$ will be explicated from the vector $U^{N_1}$ in \eqref{UN}.
A direct calculation shows that
\begin{equation*}
\langle\chi_{\omega_1} U(t,x), \phi_n\rangle = \left\langle \sum_{i=1}^{N_1} u_i(t) \chi_{\omega_1} \phi_i, \phi_n \right\rangle = \sum_{i=1}^{N_1} u_i(t) \langle \phi_i, \phi_n \rangle_{L^2(\omega_1)},
\end{equation*}
which leads to the following equation for $n\in\mathbb{N}^+$
\begin{equation}\label{fast-sub}
\dot{z}_n(t)=\bigl(-\lambda_n+\tfrac{c^2}{4}\bigr)z_n(t)
-\tfrac{1}{2}\langle|\nabla z(t,\cdot)|^2,\phi_n\rangle
+\sum_{i=1}^{N_1}\langle\phi_i,\phi_n\rangle_{L^2(\omega_1)}u_i(t).
\end{equation}
Define 
\begin{equation}\label{A}
\begin{cases}
Z^{N_1}(t)=[z_1(t),\ldots,z_{N_1}(t)]^{\top},\quad
U^{N_1}(t)=[u_1(t),\ldots,u_{N_1}(t)]^{\top},\\
A_1=\diag\bigl\{-\lambda_1+\tfrac{c^2}{4},\ldots,-\lambda_{N_1}+\tfrac{c^2}{4}\bigr\},\quad
B=\bigl(\langle\phi_i,\phi_j\rangle_{L^2(\omega_1)}\bigr)_{i,j=1}^{N_1},\\
F^{N_1}(t)=\bigl[\langle|\nabla z(t,\cdot)|^2,\phi_1\rangle,\ldots,\langle|\nabla z(t,\cdot)|^2,\phi_{N_1}\rangle\bigr]^{\top}.
\end{cases}
\end{equation}
Here $Z^{N_1}(t),U^{N_1}(t),F^{N_1}(t)\in\mathbb{R}^{N_1}$ and $A_1,B\in\mathbb{R}^{N_1\times N_1}$. Then, we arrive at
 \begin{equation}\label{middle}
        \dot{Z}^{N_1}\left(t\right)=A_1Z^{N_1}\left(t\right)+ BU^{N_1}\left(t\right)-\frac{1}{2}F^{N_1}\left(t\right).
\end{equation}
Recalling  Proposition \ref{pro1}, $B$ is invertible, and it is obvious that the pair $(A_1,B)$ is controllable by the Hautus lemma \cite{hautus1969controllability}.
Since $\omega_1\subset\Omega$, orthonormality gives $B\preceq I_{N_1}$. Using also Proposition~\ref{pro2} with $\omega_0=\omega_1$ and $\lambda=\lambda_{N_1}$, we obtain
\begin{equation}\label{lambdaB}
0<\kappa_1^{-2}e^{-2\kappa_1\lambda_{N_1}^{\frac14}}\leq\lambda_{\min}(B)\leq1,
\end{equation}
where $\kappa_1=\kappa(\Omega,\omega_1,c)$.
Set $\Lambda_1=\frac{13c^2}{18}+3\sigma_1$. Since $\lambda_{N_1}\leq\Lambda_1$ by \eqref{tilde_lambda}, \eqref{lambdaB} gives
\begin{equation*}
\lambda_{\min}(B)\geq\kappa_1^{-2}e^{-2\kappa_1\Lambda_1^{\frac14}}.
\end{equation*}
We choose
\begin{equation}\label{UN}
    U^{N_1}\left(t\right)=KZ^{N_1}\left(t\right)-\gamma_1 Z^{N_1}\left(t\right),
\end{equation}
where $\gamma_1=\frac{3\sigma_1}{2\lambda_{\min}(B)}$ and
\begin{equation}\label{K}
    K=-\frac{c^2}{2\lambda_{\min}^2(B)}B^{\top}.
\end{equation}
Substituting \eqref{UN} into \eqref{middle} gives
\begin{equation}\label{ZN}
\dot{Z}^{N_1}\left(t\right)=\left(A_1+BK\right)Z^{N_1}\left(t\right)-\gamma_1  BZ^{N_1}\left(t\right)-\frac{1}{2}F^{N_1}\left(t\right).
\end{equation}
\begin{remark}
   The proposed control design can be interpreted as comprising two distinct components. The first term, $KZ^{N_1}$, is responsible for stabilizing the closed-loop system  \eqref{sys}. The second term is incorporated to guarantee that the system exhibits an exponential decay with a prescribed convergence rate.
\end{remark}

We define the Lyapunov function
\begin{equation}\label{V}
    V_1\left(t\right)=\mu_1 \left(Z^{N_1}\right)^{\top}\left(t\right)Z^{N_1}\left(t\right)+\sum_{n=N_1+1}^{\infty}z_n^2\left(t\right),
\end{equation}
where $\mu_1=\frac{9}{4\lambda_{\min}^2(B)}$.
The computation of the time derivative of $V_1(t)$ along \eqref{fast-sub} and \eqref{ZN} gives
\begin{align}
    \dot V_1(t)&=2\mu_1 (Z^{N_1})^{\top}(t)(A_1+BK)Z^{N_1}(t)
    +2\sum_{n>N_1}\bigl(-\lambda_n+\tfrac{c^2}{4}\bigr)z_n^2(t)\label{Vdot-terms}\\
    &\quad+\underbrace{2\sum_{n=N_1+1}^{\infty}\bigg\langle\chi_{\omega_1}\sum_{i=1}^{N_1} u_i \phi_i,\phi_n\bigg\rangle z_n(t)}_{:=\,\mathrm{(I)}}
    \underbrace{-2\mu_1\gamma_1 (Z^{N_1})^{\top}(t)BZ^{N_1}(t)}_{:=\,\mathrm{(II)}}\notag\\
    &\quad\underbrace{-\bigg\langle|\nabla z(t,\cdot)|^2,\mu_1\sum_{n=1}^{N_1}z_n(t)\phi_n+\sum_{n=N_1+1}^{\infty}z_n(t)\phi_n\bigg\rangle}_{:=\,\mathrm{(III)}}.\notag
\end{align}
By  the Cauchy–Schwarz inequality,  we obtain
\begin{equation}\label{spill-cs}
\mathrm{(I)}\leq 2\left\| \sum_{i=1}^{N_1} u_i \phi_i \right\|_{L^2(\Omega)} \left\| \sum_{n=N_1+1}^{\infty} z_n \phi_n \right\|_{L^2(\Omega)}.
\end{equation}
By the orthonormality of $\{\phi_n\}_{n\geq1}$ and the triangle inequality, we obtain
\begin{equation}\label{U-norm}
\left\| \sum_{i=1}^{N_1} u_i \phi_i \right\|_{L^2(\Omega)}=  | U^{N_1} | \leq | KZ^{N_1} | + | \gamma_1 Z^{N_1} |.
\end{equation}
By Young's inequality, we have
\begin{gather}
2|KZ^{N_1}(t)|\left(\sum_{n=N_1+1}^{\infty}z_n^2(t)\right)^{\frac12}
\leq \frac{9}{2c^2}|KZ^{N_1}(t)|^2
    +\frac{2c^2}{9}\sum_{n=N_1+1}^{\infty}z_n^2(t),\label{alpha}\\
2|\gamma_1 Z^{N_1}(t)|\left(\sum_{n=N_1+1}^{\infty}z_n^2(t)\right)^{\frac12}
\leq \frac{\gamma_1^2}{\sigma_1}|Z^{N_1}(t)|^2
    +\sigma_1\sum_{n=N_1+1}^{\infty}z_n^2(t).\label{alpha2}
\end{gather}
Combining \eqref{spill-cs}--\eqref{alpha2}, we obtain
\begin{equation}\label{spill-est}
\mathrm{(I)}\leq \frac{9}{2c^2}|KZ^{N_1}(t)|^2+\frac{\gamma_1^2}{\sigma_1}|Z^{N_1}(t)|^2
+\left(\frac{2c^2}{9}+\sigma_1\right)\sum_{n=N_1+1}^{\infty}z_n^2(t).
\end{equation}
By the definitions of $B$ and $\gamma_1$, we have
\begin{equation}\label{est-1}
\mathrm{(II)}=-2\mu_1\gamma_1\left\|\sum_{i=1}^{N_1}z_i\phi_i\right\|^2_{L^2(\omega_1)}
\leq-3\mu_1\sigma_1\left(Z^{N_1}\right)^{\top}(t)Z^{N_1}(t).
\end{equation}
Since $\lambda_{\min}(B)\leq1$, we have $\mu_1\geq\frac94>1$. By H\"older's inequality and the orthonormality of $\{\phi_n\}_{n\geq1}$, we obtain
\begin{align}
\mathrm{(III)}&\leq\|\nabla z\|^2_{L^4(\Omega)}
\left(\mu_1^2\sum_{n=1}^{N_1}z_n^2+\sum_{n=N_1+1}^{\infty}z_n^2\right)^{\frac12}\label{nonlin-holder}\\
&\leq\|\nabla z\|^2_{L^4(\Omega)}
\left(\mu_1^2\sum_{n=1}^{N_1}z_n^2+\mu_1\sum_{n=N_1+1}^{\infty}z_n^2\right)^{\frac12}
=\|\nabla z\|^2_{L^4(\Omega)}\bigl(\mu_1 V_1(t)\bigr)^{\frac12}.\notag
\end{align}
It remains to bound $\|\nabla z\|_{L^4(\Omega)}$. Since $d\leq3$, the Sobolev embedding theorem in \cite[Theorem 4.12]{adams2003sobolev} gives
\begin{equation}\label{grad-H2}
\|\nabla z\|_{L^4(\Omega)}\leq C_1\|z\|_{H^2(\Omega)}.
\end{equation}
The boundary $H^2$-regularity estimate for the Dirichlet Laplacian in
\cite[Section 6.3.2, Remark~(i)]{evans2010partial} yields
\begin{equation}\label{H2-Delta}
\|z\|_{H^2(\Omega)}\leq C_2\|\Delta z\|_{L^2(\Omega)},
\quad z\in H^2(\Omega)\cap H^1_0(\Omega),
\end{equation}
where $C_1,C_2>0$ depend only on $\Omega$.
Expanding $z$ in the eigenfunctions $\{\phi_n\}_{n\geq1}$ gives
\begin{equation}\label{Dc-norm}
\|\Dc z\|^2_{L^2(\Omega)}=\sum_{n=1}^{\infty}\lambda_nz_n^2\geq\lambda_1\|z\|^2_{L^2(\Omega)},\quad z\in H^2_0(\Omega).
\end{equation}
For $z\in H^2_0(\Omega)$, the triangle inequality and \eqref{Dc-norm} give
\begin{equation}\label{Delta-Dc}
\|\Delta z\|_{L^2(\Omega)}\leq
\Bigl(1+\frac{c}{2\sqrt{\lambda_1}}\Bigr)\|\Dc z\|_{L^2(\Omega)}.
\end{equation}
It follows from \eqref{grad-H2}, \eqref{H2-Delta} and \eqref{Delta-Dc} that
\begin{equation}\label{c-omega}
\|\nabla z\|_{L^4(\Omega)}\leq c_\Omega\|\Dc z\|_{L^2(\Omega)},\quad z\in H^2_0(\Omega),
\end{equation}
where $c_\Omega=C_1C_2\big(1+\frac{c}{2\sqrt{\lambda_1}}\big)$.
Substituting  \eqref{c-omega} into \eqref{nonlin-holder} yields
\begin{equation}\label{nonlin}
\mathrm{(III)}\leq c_\Omega^2\mu_1^{\frac12}V_1^{\frac12}(t)\|\Dc z\|^2_{L^2(\Omega)}.
\end{equation}
By \eqref{K} and the definition of $\mu_1$, $K=-\frac{2c^2\mu_1}{9}B^{\top}$, 
\begin{equation*}
\left(A_1+BK\right)^{\top}+\left(A_1+BK\right)+\frac{9}{2c^2\mu_1}K^{\top}K=A_1^{\top}+A_1-\frac{2c^2\mu_1}{9}BB^{\top}.
\end{equation*}
Since $\lambda_n>0$, the definition of $A_1$ in \eqref{A} implies
 \begin{equation}\label{a+a}
    A_1^{\top}+A_1\preceq \frac{c^2}{2}I_{N_1}-\diag\{\lambda_1,\lambda_2,\ldots,\lambda_{N_1}\}.
 \end{equation}
For the term involving $BB^\top$, the identity $\mu_1\lambda_{\min}^2(B)=\frac94$ gives
 \begin{equation}\label{BB}
     \frac{2c^2\mu_1}{9}BB^{\top}\succeq\frac{2c^2\mu_1}{9}\lambda_{\min}^2\left(B\right)I_{N_1}=\frac{c^2}{2}I_{N_1}.
 \end{equation}
Applying \eqref{a+a} and \eqref{BB} yields
 \begin{equation}\label{A+}
    \left(A_1+BK\right)^{\top}+\left(A_1+BK\right)+\frac{9}{2c^2\mu_1}K^{\top}K\preceq-\diag\{\lambda_1,\lambda_2,\ldots,\lambda_{N_1}\}.
 \end{equation}
The inequality $\lambda_n>\Lambda_1$ for $n>N_1$ implies
\begin{equation}\label{N1}
    -\lambda_n+\frac{13c^2}{18}+\sigma_1\leq -2\sigma_1,\enspace n> N_1.
\end{equation}
Combining \eqref{spill-est}, \eqref{est-1}, \eqref{A+} and \eqref{N1}, we obtain
\begin{equation}\label{V-lin}
\dot V_1(t)-\mathrm{(III)}
\leq -2\sigma_1 V_1(t)-\mu_1\sum_{n=1}^{N_1}\lambda_nz_n^2(t)-\sum_{n=N_1+1}^{\infty}\lambda_nz_n^2(t).
\end{equation}
Since $\mu_1\geq1$, \eqref{Dc-norm} gives
\begin{equation}\label{V-Dc}
\mu_1\sum_{n=1}^{N_1}\lambda_nz_n^2(t)+\sum_{n=N_1+1}^{\infty}\lambda_nz_n^2(t)\geq\|\Dc z(t,\cdot)\|^2_{L^2(\Omega)}.
\end{equation}
Together, \eqref{nonlin}, \eqref{V-lin} and \eqref{V-Dc} yield
\begin{equation}\label{dotV3}
\dot{V_1}\left(t\right)\leq-2\sigma_1 V_1\left(t\right)-\|\Dc z(t,\cdot)\|^2_{L^2(\Omega)}\Big(1-c_\Omega^2\mu_1^{\frac12}V_1^{\frac12}(t)\Big).
\end{equation}
  Suppose that $V_1(0)<c_\Omega^{-4}\mu_1^{-1}$ and set $T:=\inf\{t>0:V_1(t)\geq c_\Omega^{-4}\mu_1^{-1}\}$, with $\inf\varnothing=+\infty$.
  Since $V_1$ is continuous, $T>0$. By \eqref{dotV3}, we have
  \begin{equation*}
  \dot{V_1}(t)\leq-2\sigma_1 V_1(t),\quad t\in[0,T).
  \end{equation*}
  If $T<\infty$, integration and continuity at $T$ give
  \begin{equation*}
  c_\Omega^{-4}\mu_1^{-1}\leq V_1(T)\leq e^{-2\sigma_1 T}V_1(0)\leq V_1(0),
  \end{equation*}
  contradicting the assumption on $V_1(0)$. Hence, $T=\infty$, and \eqref{dotV3} gives
  \begin{equation*}
  V_1(t)\leq e^{-2\sigma_1 t}V_1(0),\quad t\geq0.
  \end{equation*}
  Since $V_1(0)\leq\mu_1\|z^0\|^2_{L^2(\Omega)}$,
  it suffices to assume
  \begin{equation}\label{radius1}
  \|z^0\|_{L^2(\Omega)}<c_\Omega^{-2}\mu_1^{-1}=\frac{4}{9}c_\Omega^{-2}\lambda_{\min}^2(B).
  \end{equation}
Thus, we obtain
\begin{equation*}
\|z(t,\cdot)\|_{L^2(\Omega)}
\leq V_1^{\frac12}(t)\leq e^{-\sigma_1 t}V_1^{\frac12}(0)
\leq\frac{3e^{-\sigma_1 t}}{2\lambda_{\min}(B)}\|z^0\|_{L^2(\Omega)}.
\end{equation*}
Therefore, we arrive at the following result.

\begin{theorem}
Consider system~\eqref{sys} with some $c>0$ and $d\in\{1,2,3\}$, and the state-feedback control law~\eqref{U} together with \eqref{A}, \eqref{UN} and \eqref{K}.  Let $\sigma_1>0$ be a prescribed decay rate. Let $N_1$ be given by~\eqref{tilde_lambda}. Then, for every initial condition $z^0\in H^2_0(\Omega)$ satisfying \eqref{radius1}, the closed-loop system is exponentially stable with decay rate $\sigma_1$. For $t\geq0$, we have
\[
\|z(t,\cdot)\|_{L^2(\Omega)}
\leq\frac{3e^{-\sigma_1 t}}{2\lambda_{\min}(B)}\|z^0\|_{L^2(\Omega)}
\leq\frac32\kappa_1^2 e^{2\kappa_1(\frac{13c^2}{18}+3\sigma_1)^{\frac14}-\sigma_1 t}\|z^0\|_{L^2(\Omega)},
\]
where $\kappa_1$ is given in \eqref{lambdaB} and $c_\Omega$ in \eqref{c-omega}.
\end{theorem}

\section{Output-feedback control}\label{sec:output-feedback}
In the previous section, the proposed state-feedback control law achieves exponential stabilization of system~\eqref{sys} with a prescribed decay rate and an explicit quantitative decay coefficient. We now turn to the output-feedback control problem based on the measurement~\eqref{y}. To this end, we first construct an observer that tracks the state of system~\eqref{sys} in real time.
\subsection{Observer design}
Let $\sigma_2>0$ be a prescribed decay rate. Define
\begin{equation}\label{tilde_lambda1}
    N_2=\max\Big\{n\in\mathbb N^+:\lambda_n\le \frac{13c^2}{18}+3\sigma_2\Big\}.
\end{equation}
Let $C=\left( \langle\phi_i, \phi_j \rangle_ {L^2\left(\omega_2\right)}\right)_{i,j=1}^{N_2}\in\mathbb{R}^{N_2\times N_2}$, and let $\lambda_{\min}(C)$ denote its minimum eigenvalue. As in the estimate for $B$, we have $0\prec C\preceq I_{N_2}$, and Proposition \ref{pro2} with $\lambda=\lambda_{N_2}$ and $\omega_0=\omega_2$ gives
\begin{equation*}
\lambda_{\min}(C)\geq\kappa_2^{-2}e^{-2\kappa_2\lambda_{N_2}^{\frac14}},
\end{equation*}
where $\kappa_2=\kappa(\Omega,\omega_2,c)$.
Set $\Lambda_2=\frac{13c^2}{18}+3\sigma_2$. Since $\lambda_{N_2}\leq\Lambda_2$ by \eqref{tilde_lambda1}, we have
\begin{equation*}
\lambda_{\min}(C)\geq\kappa_2^{-2}e^{-2\kappa_2\Lambda_2^{\frac14}}.
\end{equation*}
We construct an infinite-dimensional observer for system \eqref{sys} of the form
\begin{equation}\label{hatz}
\begin{aligned}
    \dot{\hat{z}}\left(t,x\right)=&-\Delta^2 \hat{z}\left(t,x\right)-c\Delta \hat{z}\left(t,x\right)-\frac{1}{2}\left|\nabla \hat{z}\left(t,x\right)\right|^2+\chi_{\omega_1} U\left(t,x\right)\\
    &+\sum_{i,j=1}^{N_2}\left[ \left(l_{ij}+\gamma_2 \delta_{ij}\right)\left(\int_{\omega_2}z\phi_j\;dx-\int_{\omega_2}\hat{z}\phi_j\;dx\right)\phi_i \right].
\end{aligned}
\end{equation}
Here, $\gamma_2=\frac{3\sigma_2}{2\lambda_{\min}(C)}$ and the observer gain $L=(l_{ij})_{i,j=1}^{N_2}\in\mathbb{R}^{N_2\times N_2}$ is
\begin{equation}\label{obs-gain}
    L=\frac{c^2}{2\lambda_{\min}^2(C)}C^{\top}.
\end{equation}
Assume that the initial value of $\hat{z}$ is $\hat{z}_0\in H^2_0(\Omega)$.
Let $e(t,x)=z(t,x)-\hat{z}(t,x)$ denote the estimation error.
By \eqref{sys}, \eqref{hatz} and the identity $|\nabla z|^2-|\nabla\hat z|^2=\nabla e\cdot(2\nabla z-\nabla e)$, the error satisfies
\begin{equation*}
\begin{aligned}
    \dot{e}(t,x)=&-\Delta^2 e\left(t,x\right)-c\Delta e\left(t,x\right)-\frac{1}{2}\nabla e\left(t,x\right)\cdot\left(2\nabla z\left(t,x\right)-\nabla e\left(t,x\right)\right)\\
    &-\sum_{i,j=1}^{N_2}\left[ \left(l_{ij}+\gamma_2\delta_{ij}\right)\left(\int_{\omega_2}z\phi_j\;dx-\int_{\omega_2}\hat{z}\phi_j\;dx\right)\phi_i \right].
\end{aligned}
\end{equation*}
Let $e_n(t)=\langle e(t,\cdot),\phi_n\rangle$ for $n\geq1$. For $j=1,\ldots,N_2$, we write the measurement difference as
\begin{equation*}
\int_{\omega_2}e\phi_j\,dx=\sum_{i=1}^{N_2}e_i(t)\langle\phi_i,\phi_j\rangle_{L^2(\omega_2)}
+\sum_{i=N_2+1}^{\infty}e_i(t)\langle\phi_i,\phi_j\rangle_{L^2(\omega_2)}.
\end{equation*}
Set $E^{N_2}(t)=\bigl[e_1(t),\ldots,e_{N_2}(t)\bigr]^{\top}\in\mathbb{R}^{N_2}$. 
The error modes satisfy
\begin{equation}\label{errormode}
\left\{
\begin{aligned}
 \dot{E}^{N_2}(t)&=(A_2-LC-\gamma_2 C)E^{N_2}(t)
   -(L+\gamma_2I_{N_2})\zeta(t)-\tfrac12 F^{N_2}(t),\\
 \dot{e}_n(t)&=(-\lambda_n+\tfrac{c^2}{4})e_n(t)
   -\tfrac12\bigl\langle\nabla e\cdot(2\nabla z-\nabla e),\phi_n\bigr\rangle,\quad n>N_2.
\end{aligned}
\right.
\end{equation}
Here, $A_2=\diag\bigl\{-\lambda_1+\tfrac{c^2}{4},\ldots,-\lambda_{N_2}+\tfrac{c^2}{4}\bigr\}\in\mathbb{R}^{N_2\times N_2}$.
Set $\zeta(t)=\bigl(\sum_{i=N_2+1}^{\infty}e_i(t)\langle\phi_i,\phi_j\rangle_{L^2(\omega_2)}\bigr)_{j=1}^{N_2}\in\mathbb{R}^{N_2}$.
The nonlinear term is $F^{N_2}(t)=\left(\langle\nabla e\cdot(2\nabla z-\nabla e),\phi_j\rangle\right)_{j=1}^{N_2}\in\mathbb{R}^{N_2}$.
The pair $(A_2,C)$ is observable by using Proposition \ref{pro1} and the Hautus lemma \cite{hautus1969controllability}.

We define the Lyapunov function
\begin{equation}\label{V2def}
V_2(t)=\mu_2(E^{N_2})^{\top}\left(t\right)E^{N_2}\left(t\right)+\sum_{n=N_2+1}^{\infty}e_n^2\left(t\right),
\end{equation}
where $\mu_2=\frac49\lambda_{\min}^2(C)$. Since $\lambda_{\min}(C)\leq1$, we have $\mu_2\leq\frac49<1$.
The computation of the time derivative of $V_2$ along the system \eqref{errormode} gives
\begin{align}
\dot V_2(t)&=2\mu_2(E^{N_2})^{\top}(t)(A_2-LC)E^{N_2}(t)
   +2\sum_{n>N_2}\bigl(-\lambda_n+\tfrac{c^2}{4}\bigr)e_n^2(t)\label{V1dot}\\
 &\quad+\underbrace{\bigl(-2\mu_2(E^{N_2})^{\top}(t)(L+\gamma_2 I_{N_2})\zeta(t)\bigr)}_{:=\,\mathrm{(IV)}}
    \;\underbrace{-2\mu_2\gamma_2(E^{N_2})^{\top}(t)CE^{N_2}(t)}_{:=\,\mathrm{(V)}}\notag\\
 &\quad\underbrace{-\bigg\langle\nabla e\cdot(2\nabla z-\nabla e),
    \mu_2\sum_{n=1}^{N_2}e_n(t)\phi_n+\sum_{n=N_2+1}^{\infty}e_n(t)\phi_n\bigg\rangle}_{:=\,\mathrm{(VI)}}.\notag
\end{align}
By the definition of $\mathrm{(IV)}$, we have
\begin{equation}\label{IV-split}
\mathrm{(IV)}=-2\mu_2\left(E^{N_2}\right)^{\top}(t)L\zeta(t)-2\mu_2\gamma_2\left(E^{N_2}\right)^{\top}(t)\zeta(t).
\end{equation}
Young's inequality yields
\begin{equation}\label{young}
    -2\mu_2\left(E^{N_2}\right)^{\top}(t)L\zeta(t) \leq\frac{9\mu_2^2}{2c^2}\left(E^{N_2}\right)^{\top}(t)LL^{\top}E^{N_2}(t)+\frac{2c^2}{9}\zeta^{\top}\zeta(t)
\end{equation}
and, since $\mu_2\gamma_2^2=\sigma_2^2$,
\begin{equation}\label{young2}
-2\mu_2\gamma_2\left(E^{N_2}\right)^{\top}(t)\zeta(t)
\leq\mu_2\sigma_2\left(E^{N_2}\right)^{\top}(t)E^{N_2}(t)+\sigma_2\zeta^{\top}(t)\zeta(t).
\end{equation}

It remains to estimate $\zeta^{\top}(t)\zeta(t)$. Let $\tilde{e}(t,x) = \sum_{n=N_2+1}^{\infty} e_n(t)\phi_n(x)$. For $j=1,\ldots,N_2$, we have
\begin{equation*}
\sum_{n=N_2+1}^{\infty}e_n(t)\langle\phi_n,\phi_j\rangle_{L^2(\omega_2)}
=\langle\chi_{\omega_2}\tilde{e},\phi_j\rangle_{L^2(\Omega)}.
\end{equation*}
It follows from Parseval's identity that
\begin{equation}\label{zeta}
\zeta^\top(t)\zeta(t)
=\sum_{j=1}^{N_2}\langle\chi_{\omega_2}\tilde{e},\phi_j\rangle_{L^2(\Omega)}^2
\leq\|\chi_{\omega_2}\tilde{e}\|_{L^2(\Omega)}^2
\leq\sum_{n=N_2+1}^{\infty}e_n^2(t).
\end{equation}
Using \eqref{young}, \eqref{young2} and \eqref{zeta} in \eqref{IV-split}, we get
\begin{equation}\label{zeta-est}
\mathrm{(IV)}\leq\mu_2(E^{N_2})^{\top}(t)\bigl(\tfrac{9\mu_2}{2c^2}LL^{\top}+\sigma_2 I_{N_2}\bigr)E^{N_2}(t)
+\bigl(\tfrac{2c^2}{9}+\sigma_2\bigr)\sum_{n=N_2+1}^{\infty}e_n^2(t).
\end{equation}
The definition of $C$ and $\gamma_2\lambda_{\min}(C)=\frac{3\sigma_2}{2}$ give
\begin{equation}\label{specC-est}
\begin{aligned}
  \mathrm{(V)}\!\leq\! -2 \mu_2 \gamma_2 \lambda_{\min}(C)\left(E^{N_2}\right)^{\top}(t)E^{N_2}(t) \!=\!-3\mu_2\sigma_2\left(E^{N_2}\right)^{\top}(t)E^{N_2}(t).
\end{aligned}
\end{equation}
By H\"older's inequality, the orthonormality of $\{\phi_n\}_{n\geq1}$ and $\mu_2\leq1$, we have
\begin{equation}\label{nonlin2-holder}
\begin{aligned}
\mathrm{(VI)}&\leq\|\nabla e\|_{L^4(\Omega)}\|2\nabla z-\nabla e\|_{L^4(\Omega)}
\biggl(\mu_2^2\sum_{n=1}^{N_2}e_n^2+\sum_{n=N_2+1}^{\infty}e_n^2\biggr)^{\frac12}\\
&\leq \|\nabla e\|_{L^4(\Omega)}\|2\nabla z-\nabla e\|_{L^4(\Omega)}V_2^{\frac12}(t).
\end{aligned}
\end{equation}
The triangle inequality and \eqref{c-omega} give
\begin{equation}\label{e-z-L4}
\begin{aligned}
&\|\nabla e\|_{L^4(\Omega)}\|2\nabla z-\nabla e\|_{L^4(\Omega)}\\
\leq{}&\|\nabla e\|_{L^4(\Omega)}
   \bigl(2\|\nabla z\|_{L^4(\Omega)}+\|\nabla e\|_{L^4(\Omega)}\bigr)\\
\leq{}&c_\Omega^2\|\Dc e\|_{L^2(\Omega)}
   \Bigl(2\|\Dc z\|_{L^2(\Omega)}+\|\Dc e\|_{L^2(\Omega)}\Bigr).
\end{aligned}
\end{equation}
Inserting \eqref{e-z-L4} into \eqref{nonlin2-holder} yields
\begin{equation}\label{nonlin2}
\begin{aligned}
\mathrm{(VI)}&\leq c_\Omega^2V_2^{\frac12}(t)\|\Dc e\|_{L^2(\Omega)}\bigl(2\|\Dc z\|_{L^2(\Omega)}+\|\Dc e\|_{L^2(\Omega)}\bigr).
\end{aligned}
\end{equation}
It remains to treat the first two terms on the right-hand side of \eqref{V1dot}. Similar to \eqref{a+a}--\eqref{A+}, \eqref{obs-gain} gives
\begin{equation}\label{A+AT}
    (A_2-LC)+(A_2-LC)^{\top}+\frac{9\mu_2}{2c^2}LL^{\top}\preceq-\diag\{\lambda_1,\lambda_2,\ldots,\lambda_{N_2}\}.
\end{equation} Since $\lambda_n>\Lambda_2$ for $n>N_2$, we have
\begin{equation}\label{truncation}
-2\lambda_n+\frac{13c^2}{18}+\sigma_2\le -2\sigma_2-\lambda_n,\enspace n>N_2.
\end{equation}
Substituting \eqref{zeta-est}, \eqref{specC-est}, \eqref{A+AT} and \eqref{truncation} into \eqref{V1dot}, we get
\begin{equation}\label{V1-lin}
\dot V_2(t)-\mathrm{(VI)}
\leq -2\sigma_2 V_2(t)-\mu_2\sum_{n=1}^{N_2}\lambda_ne_n^2(t)-\sum_{n=N_2+1}^{\infty}\lambda_ne_n^2(t).
\end{equation}
From \eqref{Dc-norm} and $\mu_2\leq1$, it follows that
\begin{equation}\label{V1-Dc}
\mu_2\sum_{n=1}^{N_2}\lambda_ne_n^2(t)+\sum_{n=N_2+1}^{\infty}\lambda_ne_n^2(t)
\geq\mu_2\|\Dc e(t,\cdot)\|^2_{L^2(\Omega)}.
\end{equation}
Combining \eqref{nonlin2}, \eqref{V1-lin} and \eqref{V1-Dc}, we obtain
\begin{align}
\dot V_2(t)&\leq -2\sigma_2 V_2(t)-\mu_2\|\Dc e\|^2_{L^2(\Omega)}+c_\Omega^2V_2^{\frac12}(t)\label{V1final}\\
 &\quad\times\|\Dc e\|_{L^2(\Omega)}
  \bigl(2\|\Dc z\|_{L^2(\Omega)}+\|\Dc e\|_{L^2(\Omega)}\bigr).\notag
\end{align}
Because of the term $2c_\Omega^2V_2^{\frac12}(t)\|\Dc e\|_{L^2(\Omega)}\|\Dc z\|_{L^2(\Omega)}$ on the right-hand side of \eqref{V1final}, the estimate \eqref{V1final} does not give quantitative rapid stabilization of the error system. In the next subsection, a suitable Lyapunov function guarantees quantitative rapid stabilization under output feedback.

\subsection{Observer-based feedback control}
Define $\hat{Z}^{N_1}=(\langle\hat z,\phi_j\rangle)_{j=1}^{N_1}\in\mathbb R^{N_1}$, where $\hat{z}$ refers to the observer for system \eqref{sys}, defined in \eqref{hatz}.
The observer-based feedback control law is proposed as follows
\begin{equation}\label{newU}
   \hat{U}^{N_1}(t)=K\hat Z^{N_1}(t)-\gamma_1 \hat Z^{N_1}(t),
\end{equation}
where $\gamma_1$ and $K$ are given in \eqref{UN} and \eqref{K}.

Define the input operator $\mathcal{B}:\mathbb R^{N_1}\to L^2(\Omega)$ by $\mathcal{B}v=\chi_{\omega_1}\sum_{i=1}^{N_1}v_i\phi_i$ for $v=(v_1,\ldots,v_{N_1})^{\top}\in\mathbb R^{N_1}$.
The feedback operator $\mathcal K:L^2(\Omega)\to\mathbb R^{N_1}$ is given by $\mathcal K f=(K-\gamma_1 I_{N_1})(\langle f,\phi_j\rangle)_{j=1}^{N_1}$, where $\gamma_1$ and $K$ are given below \eqref{UN} and in \eqref{K}, respectively.
By orthonormality, \eqref{K} and $B\preceq I_{N_1}$, we have 
\begin{equation}\label{norm-bk}
    \|\mathcal B\mathcal K\|_{\mathscr L(L^2(\Omega))}\leq\|K\|_2+\gamma_1\leq M_3,
\end{equation}
where $\|K\|_2$ denotes the matrix $2$-norm and $M_3=\frac{2c^2\mu_1}{9}+\gamma_1$.
Define the measurement operator $\mathcal C:L^2(\Omega)\to\mathbb R^{N_2}$ by $\mathcal C f=(\langle f,\phi_j\rangle_{L^2(\omega_2)})_{j=1}^{N_2}$.
Define the injection operator $\mathcal L:\mathbb R^{N_2}\to L^2(\Omega)$ by $\mathcal L \eta=\sum_{i=1}^{N_2}[(L+\gamma_2 I_{N_2})\eta]_i\phi_i$ for $\eta\in\mathbb R^{N_2}$, where $\gamma_2$ and $L$ are given below \eqref{hatz} and in \eqref{obs-gain}, respectively.

Combining \eqref{sys}, \eqref{hatz} and \eqref{newU}, we obtain the closed-loop system
\begin{equation}\label{evo}
\dot\xi(t)=\mathcal A_0\xi(t)+\mathcal F(\xi(t)),\qquad \xi(0)=\xi_0,
\end{equation}
where $\xi=\mathrm{col}\{z,e\}$ and $\xi_0=\mathrm{col}\{z^0,z^0-\hat z_0\}$.
We equip $L^2(\Omega)\times L^2(\Omega)$ and $H_0^2(\Omega)\times H_0^2(\Omega)$ with the norms $\|\xi\|_{L^2\times L^2}^2=\|z\|_{L^2(\Omega)}^2+\|e\|_{L^2(\Omega)}^2$ and $\|\xi\|_{H_0^2\times H_0^2}^2=\|\Dc z\|_{L^2(\Omega)}^2+\|\Dc e\|_{L^2(\Omega)}^2$, respectively.
The operator $\mathcal A_0=-\diag\{\Dc^2,\Dc^2\}$ has domain $(H^4(\Omega)\cap H_0^2(\Omega))^2$. The map $\mathcal F:H_0^2(\Omega)\times H_0^2(\Omega)\to L^2(\Omega)\times L^2(\Omega)$ is given by
\[
\begin{aligned}
\mathcal F(\xi)={}&\underbrace{\mathrm{col}\bigl\{\!
\tfrac{c^2}{4}z\!+\!\mathcal B\mathcal K(z\!-\!e),
\tfrac{c^2}{4}e\!-\!\mathcal L\mathcal C e
\!\bigr\}}_{:=\,\mathcal F_1(\xi)}\!+\!\mathrm{col}\bigl\{\!
-\tfrac12|\nabla z|^2,
-\tfrac12\nabla e\cdot(2\nabla z\!-\!\nabla e)
\!\bigr\}.
\end{aligned}
\]
The operator $\mathcal{A}_0$ is self-adjoint and its eigenvalues are $-\lambda_n<0$. By \cite[Theorems~1.7.7 and~2.5.2]{pazy2012semigroups}, $\mathcal{A}_0$ generates an analytic semigroup on $L^2(\Omega)\times L^2(\Omega)$.
By \eqref{norm-bk}, we have
\begin{equation}\label{F-linear-diff}
\begin{aligned}
&\|\mathcal F_1(\xi)-\mathcal F_1(\bar\xi)\|_{L^2\times L^2}\\
\leq{}&\frac{c^2}{4}\|\xi-\bar\xi\|_{L^2\times L^2}+M_3\|(z-\bar z)-(e-\bar e)\|_{L^2(\Omega)}+\|\mathcal L\mathcal C\|_{\mathscr L(L^2(\Omega))}\|e-\bar e\|_{L^2(\Omega)}\\
\leq{}&C_3\|\xi-\bar\xi\|_{L^2\times L^2},
\end{aligned}
\end{equation}
where $C_3=\frac{c^2}{4}+\sqrt{2}M_3+\|\mathcal L\mathcal C\|_{\mathscr L(L^2(\Omega))}$.
For the term $-\frac12|\nabla z|^2$, we use the identity
\begin{equation}\label{F-z-identity}
|\nabla z|^2-|\nabla \bar z|^2=\nabla(z+\bar z)\cdot\nabla(z-\bar z).
\end{equation}
By \eqref{c-omega}, \eqref{F-z-identity} and H\"older's inequality, we have
\begin{equation}\label{F-z-holder}
\begin{aligned}
\frac12\big\||\nabla z|^2-|\nabla \bar z|^2\big\|_{L^2(\Omega)}
&\leq\frac12\|\nabla(z+\bar z)\|_{L^4(\Omega)}\|\nabla(z-\bar z)\|_{L^4(\Omega)}\\
&\leq\frac{c_\Omega^2}{2}\|\Dc(z+\bar z)\|_{L^2(\Omega)}\|\Dc(z-\bar z)\|_{L^2(\Omega)}.
\end{aligned}
\end{equation}
Then, \eqref{F-z-holder} gives
\begin{equation}\label{F-z-diff}
\frac12\big\||\nabla z|^2-|\nabla \bar z|^2\big\|_{L^2(\Omega)}
\leq\frac{c_\Omega^2}{2}
\left(\|\xi\|_{H_0^2\times H_0^2}+\|\bar\xi\|_{H_0^2\times H_0^2}\right)\|\xi-\bar\xi\|_{H_0^2\times H_0^2}.
\end{equation}
For the term $-\frac12\nabla e\cdot(2\nabla z-\nabla e)$, we use the identity
\begin{equation}\label{F-e-identity}
\begin{aligned}
&\nabla e\cdot(2\nabla z-\nabla e)-\nabla \bar e\cdot(2\nabla \bar z-\nabla \bar e)\\
={}&\nabla(e-\bar e)\cdot\nabla(z+\bar z-e-\bar e)+\nabla(e+\bar e)\cdot\nabla(z-\bar z).
\end{aligned}
\end{equation}
As in \eqref{F-z-holder} and \eqref{F-z-diff}, the first term on the right-hand side of \eqref{F-e-identity} satisfies
\begin{equation}\label{F-e-first}
\begin{aligned}
&\|\nabla(e-\bar e)\cdot\nabla(z+\bar z-e-\bar e)\|_{L^2(\Omega)}\\
\leq{}&c_\Omega^2\|\Dc(e-\bar e)\|_{L^2(\Omega)}\|\Dc(z+\bar z-e-\bar e)\|_{L^2(\Omega)}\\
\leq{}&\sqrt2c_\Omega^2\bigl(\|\xi\|_{H_0^2\times H_0^2}+\|\bar\xi\|_{H_0^2\times H_0^2}\bigr)\|\xi-\bar\xi\|_{H_0^2\times H_0^2}.
\end{aligned}
\end{equation}
and, similarly, the second term satisfies
\begin{equation}\label{F-e-second}
\|\nabla(e+\bar e)\cdot\nabla(z-\bar z)\|_{L^2(\Omega)}
\leq c_\Omega^2\bigl(\|\xi\|_{H_0^2\times H_0^2}+\|\bar\xi\|_{H_0^2\times H_0^2}\bigr)\|\xi-\bar\xi\|_{H_0^2\times H_0^2}.
\end{equation}
Combining \eqref{F-e-identity}, \eqref{F-e-first} and \eqref{F-e-second}, we obtain
\begin{equation}\label{F-e-diff}
\begin{aligned}
&\frac12\|\nabla e\cdot(2\nabla z-\nabla e)-\nabla \bar e\cdot(2\nabla \bar z-\nabla \bar e)\|_{L^2(\Omega)}\\
\leq{}&\frac{3c_\Omega^2}{2}
  \bigl(\|\xi\|_{H_0^2\times H_0^2}+\|\bar\xi\|_{H_0^2\times H_0^2}\bigr)\|\xi-\bar\xi\|_{H_0^2\times H_0^2}.
\end{aligned}
\end{equation}
Combining \eqref{F-linear-diff}, \eqref{F-z-diff} and \eqref{F-e-diff}, we obtain
\begin{equation}\label{F-lip}
\begin{aligned}
\|\mathcal F(\xi)-\mathcal F(\bar\xi)\|_{L^2\times L^2}
 &\leq C_3\|\xi-\bar\xi\|_{L^2\times L^2}\\
 &\quad+2c_\Omega^2\left(\|\xi\|_{H_0^2\times H_0^2}+\|\bar\xi\|_{H_0^2\times H_0^2}\right)\|\xi-\bar\xi\|_{H_0^2\times H_0^2}.
\end{aligned}
\end{equation}
By \eqref{Dc-norm}, \eqref{F-lip} and \cite[Theorem~3.3.3]{henry1981geometric}, for each $\xi_0\in H_0^2(\Omega)\times H_0^2(\Omega)$, \eqref{evo} has a unique local solution
\[
\xi\in C\bigl([0,T_{\max});H_0^2(\Omega)\times H_0^2(\Omega)\bigr),
\]
where $T_{\max}\in(0,\infty]$ is the maximal existence time.

Let $\sigma_2\geq\sigma_1$ and define the Lyapunov function
\begin{equation}\label{W}
V(t)=V_1(t)+\rho V_2(t),\qquad
\rho=\frac{\mu_1 M_3^2}{\sigma_1\sigma_2\mu_2}>0.
\end{equation}
For $t\in(0,T_{\max})$, combining \eqref{Vdot-terms}, \eqref{V1dot} and \eqref{newU} gives
\begin{equation}\label{Wder}
\begin{aligned}
\dot V(t)&=2\mu_1(Z^{N_1})^{\top}(t)(A_1+BK)Z^{N_1}(t)
    +\mathrm{(I)}+\mathrm{(II)}+\mathrm{(III)}\\
  &\quad+2\rho\mu_2(E^{N_2})^{\top}(t)(A_2-LC)E^{N_2}(t)
    +\rho\bigl(\mathrm{(IV)}+\mathrm{(V)}+\mathrm{(VI)}\bigr)\\
  &\quad+2\sum_{n>N_1}\bigl(-\lambda_n+\tfrac{c^2}{4}\bigr)z_n^2(t)
    +2\rho\sum_{n>N_2}\bigl(-\lambda_n+\tfrac{c^2}{4}\bigr)e_n^2(t)\\
  &\quad\underbrace{-2\Big\langle\mathcal B\mathcal K e,\mu_1\sum_{n=1}^{N_1}z_n\phi_n+\sum_{n=N_1+1}^{\infty}z_n\phi_n\Big\rangle}_{:=\,\mathrm{(VII)}}.
\end{aligned}
\end{equation}
As in \eqref{nonlin-holder}, by the definition of $\rho$ in \eqref{W}, we obtain
\begin{equation}\label{VII-est}
\mathrm{(VII)}\leq 2M_3\mu_1^{\frac12}V_1^{\frac12}(t)\|e\|_{L^2(\Omega)}
\leq \sigma_1 V_1(t)+\rho\sigma_2 V_2(t).
\end{equation}
Continuing the estimate of $\mathrm{(VI)}$ from \eqref{nonlin2}, we multiply by $\rho$, use \eqref{W}, and apply Young's inequality to the cross term to obtain
\begin{align}
\rho\,\mathrm{(VI)}\leq{}&c_\Omega^2\sqrt{\rho}\,\sqrt{\rho V_2}\|\Dc e\|_2
  \Bigl(2\|\Dc z\|_2+\|\Dc e\|_2\Bigr)\notag\\
\leq{}&c_\Omega^2 V^{\frac12}\bigl(\!\tfrac{2}{\sqrt{\mu_2}}\|\Dc z\|_2
   \|\sqrt{\rho\mu_2}\,\Dc e\|_2+\sqrt{\rho}\|\Dc e\|_2^2\bigr)\notag\\
\leq{}&c_\Omega^2 V^{\frac12}\Bigl(\mu_2^{-\frac12}\|\Dc z\|_2^2
   +\bigl(\rho\sqrt{\mu_2}+\sqrt{\rho}\bigr)\|\Dc e\|_2^2\Bigr),\label{Wcross}
\end{align}
where $\|\cdot\|_2$ denotes the $L^2(\Omega)$ norm.
Combining \eqref{dotV3}, \eqref{V1final}, \eqref{Wder}, \eqref{VII-est} and \eqref{Wcross}, we obtain
\begin{equation}\label{Wdot}
\dot V(t)\leq-\sigma_1 V(t)
-\bigl(1-c_*V^{\frac12}(t)\bigr)
\Bigl\|\mathrm{col}\bigl\{z(t),\sqrt{\rho\mu_2}\,e(t)\bigr\}\Bigr\|^2_{H_0^2\times H_0^2},
\end{equation}
where
\begin{equation}\label{cstar}
c_*=c_\Omega^2\left(\mu_1^{\frac12}+\mu_2^{-\frac12}+\rho^{-\frac12}\mu_2^{-1}\right).
\end{equation}
We obtain the following result.
\begin{theorem}\label{thm3}
Consider the closed-loop system \eqref{evo}.
Let $\sigma_1>0$ be a prescribed decay rate. Choose $\sigma_2\geq\sigma_1$ for the observer design.
Let the controller order $N_1$ and the observer order $N_2$ be given by \eqref{tilde_lambda} and \eqref{tilde_lambda1}, respectively.
Then, for all initial values $z^0,\hat z_0\in H^2_0(\Omega)$ satisfying
$\frac{9}{4\lambda_{\min}^2(B)}\|z^0\|^2_{L^2(\Omega)}+\rho\|z^0-\hat z_0\|^2_{L^2(\Omega)}<c_*^{-2}$,
the closed-loop system has a unique classical solution
\[
\xi\in C\bigl([0,\infty);H_0^2(\Omega)\times H_0^2(\Omega)\bigr),
\]
and the system \eqref{sys} achieves quantitative rapid stabilization with decay rate $\frac{\sigma_1}{2}$. Specifically, for $t\geq0$,
\begin{equation}\label{final}
\|z(t)\|_2^2+\frac{4\rho}{9}\lambda_{\min}^2(C)\|e(t)\|_2^2
\leq\left(\frac{9\|z^0\|_2^2}{4\lambda_{\min}^2(B)}+\rho\|z^0-\hat z_0\|_2^2\right)e^{-\sigma_1 t},
\end{equation}
where $\rho$ and $c_*$ are given by \eqref{W} and \eqref{cstar}, respectively.
\end{theorem}
\begin{proof}
{By \eqref{Dc-norm}, the self-adjointness of $\mathcal A_0$ and \eqref{evo}, for $t\in(0,T_{\max})$ we have
\begin{equation}\label{H2-der}
\frac{d}{dt}\|\xi\|^2_{H_0^2\times H_0^2}
=-2\langle\mathcal A_0\xi,\dot\xi\rangle_{L^2\times L^2}
=-2\langle\mathcal A_0\xi,\mathcal A_0\xi+\mathcal F(\xi)\rangle_{L^2\times L^2}.
\end{equation}
By \eqref{H2-der} and Young's inequality, we obtain
\begin{equation}\label{xider}
\frac{d}{dt}\|\xi\|^2_{H_0^2\times H_0^2}\leq\|\mathcal F(\xi)\|^2_{L^2\times L^2}.
\end{equation}
To estimate the right-hand side of \eqref{xider}, we take $\bar\xi=0$ in \eqref{F-lip}. Since $\mathcal F(0)=0$, for every $\eta\in H_0^2(\Omega)\times H_0^2(\Omega)$ we have
\begin{equation}\label{F-sq}
\|\mathcal F(\eta)\|^2_{L^2\times L^2}
\leq 2C_3^2\|\eta\|^2_{L^2\times L^2}+8c_\Omega^4\|\eta\|^4_{H_0^2\times H_0^2}.
\end{equation}
We next use \eqref{Wdot} to estimate $\|\xi\|^2_{L^2\times L^2}$.
Since $\mu_2\leq1$, the condition on $z^0$ and $\hat z_0$ gives
\begin{equation}\label{V0}
V(0)\leq\mu_1\|z^0\|^2_{L^2(\Omega)}+\rho\|z^0-\hat z_0\|^2_{L^2(\Omega)}<c_*^{-2}.
\end{equation}
Using \eqref{V0} and \eqref{Wdot} as in the argument between \eqref{dotV3}--\eqref{radius1}, we obtain
\begin{equation}\label{Wdecay}
V(t)\leq e^{-\sigma_1 t}V(0),\quad t\in[0,T_{\max}).
\end{equation}
Let $m_0=\max\{1,(\rho\mu_2)^{-1}\}$. By \eqref{V}, \eqref{V2def} and \eqref{Wdecay}, we have
\begin{equation}\label{xiL2}
\|\xi(t)\|^2_{L^2\times L^2}\leq m_0 V(t)\leq m_0V(0).
\end{equation}
Using \eqref{F-sq} with $\eta=\xi(t)$ and \eqref{xiL2} in \eqref{xider}, we obtain, for $t\in(0,T_{\max})$,
\begin{equation}\label{xi-gron}
\frac{d}{dt}\|\xi\|^2_{H_0^2\times H_0^2}\leq2C_3^2m_0V(0)+8c_\Omega^4\|\xi(t)\|^4_{H_0^2\times H_0^2}.
\end{equation}
Applying Gr\"onwall's inequality to \eqref{xi-gron}, we obtain
\begin{equation*}
\|\xi(t)\|^2_{H_0^2\times H_0^2}\leq
\Bigl(\|\xi_0\|^2_{H_0^2\times H_0^2}+2C_3^2m_0V(0)\,t\Bigr)
\exp\Bigl(8c_\Omega^4\int_0^t\|\xi(s)\|^2_{H_0^2\times H_0^2}\,ds\Bigr).
\end{equation*}
We next estimate $\int_0^t\|\xi(s)\|^2_{H_0^2\times H_0^2}\,ds$.
By \eqref{Wdot}, for $s\in(0,T_{\max})$ we have
\[
\bigl(1-c_*V^{\frac12}(s)\bigr)
\Bigl\|\mathrm{col}\bigl\{z(s),\sqrt{\rho\mu_2}\,e(s)\bigr\}\Bigr\|^2_{H_0^2\times H_0^2}
\leq -\dot V(s)-\sigma_1 V(s)\leq -\dot V(s).
\]
By \eqref{Wdecay},
\[
1-c_*V^{\frac12}(s)\geq 1-c_*V^{\frac12}(0)>0.
\]
Dividing by this positive lower bound and integrating over $[0,t]$, we obtain, for $t\in[0,T_{\max})$,
\begin{align}
\int_0^t\|\xi(s)\|^2_{H_0^2\times H_0^2}\,ds
&\leq m_0\int_0^t\Bigl\|\mathrm{col}\bigl\{z(s),\sqrt{\rho\mu_2}\,e(s)\bigr\}\Bigr\|^2_{H_0^2\times H_0^2}\,ds\notag\\
&\leq\frac{m_0}{1-c_*V^{\frac12}(0)}\int_0^t\bigl(-\dot V(s)\bigr)\,ds\notag\\
&=\frac{m_0\bigl(V(0)-V(t)\bigr)}{1-c_*V^{\frac12}(0)}
\leq\frac{m_0V(0)}{1-c_*V^{\frac12}(0)},\label{xiint}
\end{align}
which further gives
\begin{equation}\label{xi-H2bound}
\|\xi(t)\|^2_{H_0^2\times H_0^2}\leq
\Bigl(\|\xi_0\|^2_{H_0^2\times H_0^2}+2C_3^2m_0V(0)\,t\Bigr)
\exp\Bigl(\frac{8c_\Omega^4m_0V(0)}{1-c_*V^{\frac12}(0)}\Bigr).
\end{equation}
By \eqref{Dc-norm} and \eqref{F-sq}, $\mathcal F$ maps bounded subsets of $H_0^2(\Omega)\times H_0^2(\Omega)$ into bounded subsets of $L^2(\Omega)\times L^2(\Omega)$. Hence, by \eqref{xi-H2bound} and \cite[Theorem~3.3.4]{henry1981geometric}, $T_{\max}=\infty$.
By \eqref{V}, \eqref{V2def}, we have
\begin{equation}\label{V-lower}
\|z(t,\cdot)\|^2_{L^2(\Omega)}+\rho\mu_2\|e(t,\cdot)\|^2_{L^2(\Omega)}\leq V(t),\quad t\geq0.
\end{equation}
Combining \eqref{V0}, \eqref{Wdecay} and \eqref{V-lower}, we obtain, for $t\geq0$,
\begin{equation*}
\|z(t,\cdot)\|^2_{L^2(\Omega)}+\rho\mu_2\|e(t,\cdot)\|^2_{L^2(\Omega)}
\leq\left(\mu_1\|z^0\|^2_{L^2(\Omega)}+\rho\|z^0-\hat z_0\|^2_{L^2(\Omega)}\right)e^{-\sigma_1 t}.
\end{equation*}
This completes the proof.}
\end{proof}

\section{Numerical experiments}\label{numerical}
In this section, we present numerical simulation to illustrate the effectiveness of the proposed observer-based output-feedback control law \eqref{newU}. We set $\Omega=\{(r\cos\theta,r\sin\theta):0\leq r<6,\ 0\leq\theta<2\pi\}$, $\omega_1=\{(r\cos\theta,r\sin\theta):0<r<6,\ \sin(11\theta)>\sqrt2/2\}$ and $\omega_2=\{(r\cos\theta,r\sin\theta):0<r<6,\ \sin(11\theta)<-\sqrt2/2\}$.
The system parameter is chosen as $c=1$.
We choose the initial state of the original system \eqref{sys} as $z^0=10^{-4}\phi_1$, while the observer initial condition is taken as $\hat{z}_0=0$.

For system \eqref{sys} with measurement \eqref{y}, we implement the observer-based output-feedback control law \eqref{newU}.
We consider two designs, $\sigma_1=\sigma_2=1$ and $\sigma_1=\sigma_2=2$. By \eqref{tilde_lambda} and \eqref{tilde_lambda1}, the design with $\sigma_1=\sigma_2=1$ gives $N_1=N_2=14$, and the design with $\sigma_1=\sigma_2=2$ gives $N_1=N_2=17$. By a direct computation, we have $B=C=\frac14I_{N_1}$ for both designs. By \eqref{K} and \eqref{obs-gain}, we obtain $K=-2I_{N_1}$ and $L=2I_{N_2}$, and $\gamma_1=6\sigma_1$, $\gamma_2=6\sigma_2$.
Using modal decomposition method, we approximate the solution as $z(t,x)\approx\sum_{n=1}^{84}z_n(t)\phi_n(x)$.

\begin{figure}[!htb]
    \centering
    \subfigure{\includegraphics[width=0.4\linewidth]{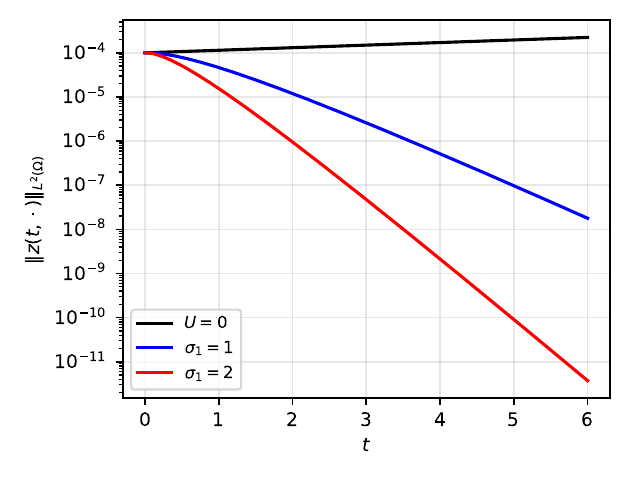}}%
    \hspace{0.08\linewidth}%
    \subfigure{\includegraphics[width=0.4\linewidth]{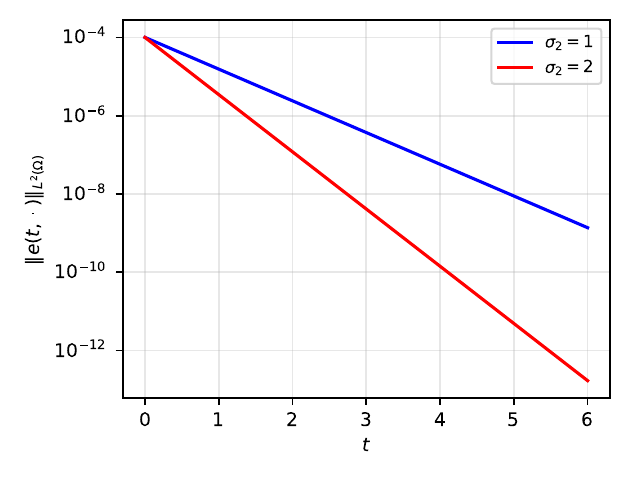}}
    \caption{Left: $\|z(t,\cdot)\|_{L^2(\Omega)}$ with $U=0$ and with $U$ given by \eqref{U} and \eqref{newU} for $\sigma_1=1$ and $\sigma_1=2$; right: $\|e(t,\cdot)\|_{L^2(\Omega)}$ with $\sigma_2=1$ and $\sigma_2=2$.}
    \label{fig:norms}
\end{figure}
The left panel of Figure~\ref{fig:norms} shows $\|z(t,\cdot)\|_{L^2(\Omega)}$ in logarithmic scale with $U=0$ and with $U$ given by \eqref{U} and \eqref{newU} for $\sigma_1=1$ and $\sigma_1=2$. Under the observer-based output-feedback control law \eqref{newU}, the norm decays exponentially. By contrast, with $U=0$, the norm remains away from zero. This comparison clearly demonstrates the effectiveness of the proposed observer-based output-feedback control strategy.
The right panel of Figure~\ref{fig:norms} shows the estimation error norm $\|e(t,\cdot)\|_{L^2(\Omega)}$ in logarithmic scale for $\sigma_2=1$ and $\sigma_2=2$. The error decays exponentially, and the decay is faster for $\sigma_2=2$, so that the observer \eqref{hatz} reconstructs the state of system \eqref{sys} from the measurement \eqref{y}.
\begin{figure}[!htb]
    \centering
    \includegraphics[width=\linewidth]{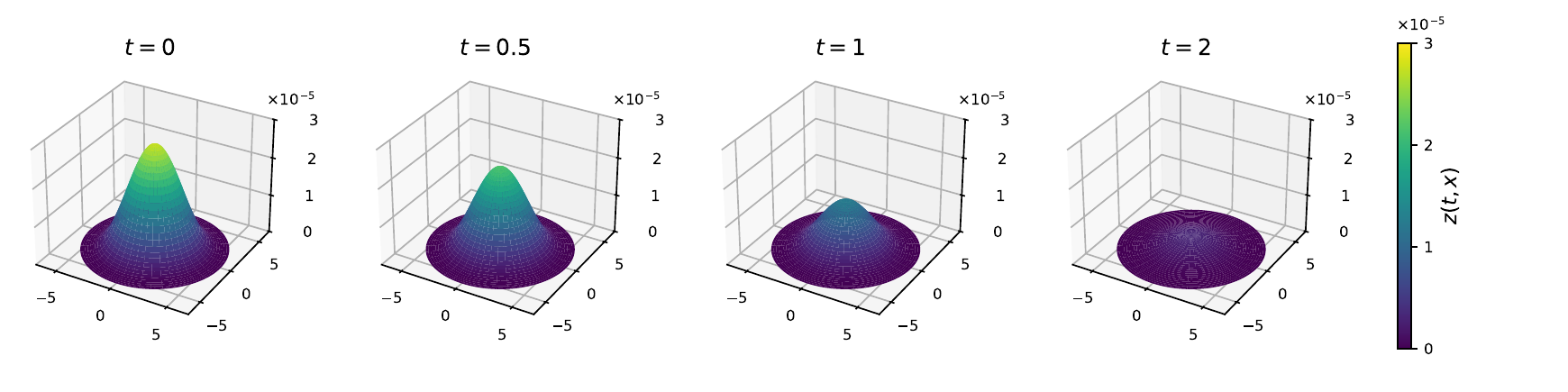}
    \caption{The closed-loop state at different times for $\sigma_1=\sigma_2=1$.}
    \label{fig:four}
\end{figure}
Figure~\ref{fig:four} illustrates the state evolution of the closed-loop system with $\sigma_1=\sigma_2=1$ at $t=0, 0.5, 1, 2$. It can be observed that the state of the system gradually converges to zero as time evolves, indicating that the system is effectively stabilized under the proposed control law.

\section{Conclusion}\label{conclusion}
In this work, we have addressed the challenge of achieving quantitative rapid stabilization for the nonlinear multi-dimensional KSE. By leveraging the modal decomposition technique and the Lebeau-Robbiano spectral inequality, we successfully constructed a finite-dimensional state-feedback control law capable of stabilizing the system locally at any prescribed exponential decay rate and quantitative decay coefficient. Moreover, we developed a Luenberger-type observer using measurements from a local subdomain. Related observer designs for parabolic systems are given in \cite{lhachemi2025boundary,wang2024delayed,liu2025output}. The integration of the state-feedback law and the observer resulted in an observer-based output-feedback control framework. By choosing a suitable Lyapunov function for the state and the estimation error, we proved that the resulting closed-loop system is well-posed and achieves local exponential stabilization with quantitative decay coefficients and an arbitrary decay rate. Numerical experiments conducted on a two-dimensional domain further validated the theoretical results, demonstrating that the proposed control strategy effectively achieves convergence.

Moving forward, several promising research avenues remain open:
\begin{itemize}
    \item Finite-time stabilization: The quantitative rapid stabilization achieved in this work provides a solid foundation for further exploring finite-time stabilization. 
    The finite-time output feedback stabilization for multi-dimensional unstable KSE remains an untapped area in the existing literature. Developing such a framework for the unstable multi-dimensional KSE by using measurements from local subdomain or boundaries is a non-trivial and valuable next step.
    \item Other boundary conditions: Extending the results to other boundary conditions, for example periodic boundary conditions on a
  torus, is an interesting problem.
\end{itemize}

\FloatBarrier
\bibliographystyle{elsarticle-num}
\setlength{\bibsep}{6pt plus 1pt minus 1pt}
\bibliography{myref}
\end{document}